\documentclass[11pt]{amsart}
\usepackage{amsmath,amssymb,amsfonts}
\usepackage{scrextend}

\newtheorem{lemma}{Lemma}
\newtheorem{theorem}{Theorem}
\theoremstyle{definition}
\newtheorem{definition}{Definition}
\newcommand{\cF}{\mathfrak{F}}
\newcommand{\cX}{\mathfrak{X}}
\newcommand{\cU}{\mathfrak{U}}
\newcommand{\cN}{\mathfrak{N}}
\newcommand{\cG}{\mathfrak{G}}

\newcommand{\Fp}{\mathrm{F}_p}
\newcommand{\MP}{\mathit{MP}}
\begin{document}
\begin{center}
{\bfseries Local formations and products of mutually permutable\\
subgroups of finite groups}\footnote{This work was supported by the
``Convergence--2030'' programme (Task~1.01.4, No.~20262141).}

\medskip
A.~F. Vasil'ev and T.~I. Vasil'eva

\end{center}

\medskip
\begin{center}\textbf{{\small Abstract}}\end{center}
\noindent

\begin{addmargin}[1cm]{1cm}
{\small We answer two questions posed by L.~A. Shemetkov in 1978 concerning
the relation between closure properties of a local formation and those
of the values of a full formation function defining it. In this paper, products of two mutually permutable subgroups belonging to a given formation are examined as closure properties, both in the general case and when the subgroups have coprime indices.}

\smallskip
\noindent\textbf{{\small Keywords:}} {\small finite group, mutually permutable product, full formation function,
local formation, weak $\MP$-closure in a class
of groups.}

\smallskip
\noindent MSC2010 20D40, 20F17.
\end{addmargin}

\section{Introduction}

All groups considered here are finite. A class of groups closed under
homomorphic images and subdirect products is called a \emph{formation}.
A formation $\cF$ is \emph{saturated} if $G/\Phi(G)\in\cF$ implies
$G\in\cF$. Gasch\"utz~\cite{Gasch} introduced the notion of a local
formation, which provides a way to construct saturated formations.
By the Gasch\"utz-Lubeseder--Schmid theorem, a formation is saturated if and only
if it is local (see \cite[Chapter~IV]{DH}).

Any mapping $U$ from the set of all classes of groups to itself is called an operation on classes of groups. A class $\cX$ is called $U$-closed if $U\cX \subseteq \cX$.
Let $U$ be an operation and let $f$ be a formation function of a formation
$\cF$. In his monograph~\cite[p.~40]{Shem}, L.~A. Shemetkov posed two
questions.
\begin{enumerate}
\item If $f(p)$ is $U$-closed for every prime $p$, is $\cF$ $U$-closed?
\item If $\cF$ is $U$-closed, is $f(p)$ $U$-closed for every prime $p$?
\end{enumerate}
These questions arose from the work of W.~P.~Kappe~\cite{Kap} and
L.~M.~Slepova~\cite{Sle}, who considered closure under products of normal
subgroups belonging to the formation, including the case of coprime
indices.

Let $\cF$ be a formation and let $G=AB$, where $A,B\in\cF$.
Products of groups in which the factors satisfy permutability conditions
on their subgroups have received considerable attention.
Following~\cite{Bolister}, we call two subgroups $A$ and $B$ of $G$
\emph{mutually permutable} if $A$ permutes with every subgroup of $B$
and $B$ permutes with every subgroup of $A$. If $G=AB$ and $A$ and $B$
are mutually permutable, we call $G$ a \emph{mutually permutable product}.
Such products have been studied extensively over the past thirty years.
The monograph~\cite{Bolister} surveys the results obtained up to 2010.
For subsequent work see, for example,
\cite{VasVasMys16,VasVasSim2017,ArtTro22,MurVas23}.

We answer Shemetkov's questions for a local formation and the values
of a full formation function defining it, taking as the operation the
product of two mutually permutable subgroups belonging to the formation.
We also consider the restriction to subgroups of coprime indices.

\begin{definition}[{\cite{VasVasSim2017}}]
A class $\cF$ of groups is called \emph{$\MP$-closed in a class $\cX$} if
$\cF\subseteq\cX$ and $\cF$ contains every $\cX$-group $G=AB$ in
which $A$ and $B$ are mutually permutable $\cF$-subgroups.
\end{definition}

\begin{definition}
A class $\cF$ of groups will be called \emph{weakly $\MP$-closed in a class $\cX$}
if $\cF\subseteq\cX$ and $\cF$ contains every $\cX$-group $G$ that
has two mutually permutable $\cF$-subgroups of coprime indices in $G$.
\end{definition}

The empty class is both $\MP$-closed and weakly $\MP$-closed in every
class $\cX$. When $\cX$ is the class of all groups, we use the terms
\emph{$\MP$-closed} and \emph{weakly $\MP$-closed}, respectively.
Write $\cU$ for the class of all supersoluble groups.

\begin{theorem}\label{Th1_2}
Let $\cF$ and $\cX$ be local formations with
$\cU\subseteq\cF\subseteq\cX$.
\begin{enumerate}
\item Suppose that $f$ and $x$ are full formation functions defining
$\cF$ and $\cX$, respectively. If $f(p)$ is $\MP$-closed in $x(p)$ for
every prime $p$, then $\cF$ is $\MP$-closed in $\cX$.
\item Let $F$ and $X$ be the canonical local definitions of
$\cF$ and $\cX$, respectively. Then $\cF$ is $\MP$-closed in $\cX$ if
and only if $F(p)$ is $\MP$-closed in $X(p)$ for every prime $p$.
\end{enumerate}
\end{theorem}

\begin{theorem}\label{Th1_4}
Let $\cF$ and $\cX$ be local formations with
$\cU\subseteq\cF\subseteq\cX$, and let $F$ and $X$ be their respective
canonical local definitions. Then $\cF$ is weakly $\MP$-closed
in $\cX$ if and only if $F(p)$ is weakly $\MP$-closed in $X(p)$ for
every prime $p$.
\end{theorem}

\section{Preliminaries}

Our notation and terminology follow~\cite{DH,Shem}.
For a group $G$, we write $|G|$ for its order and $\pi(G)$ for the set
of prime divisors of $|G|$. The Fitting subgroup of $G$ is denoted by
$\mathrm{F}(G)$. For a prime $p$, the subgroup $\Fp(G)$ is the product
of all normal $p$-nilpotent subgroups of $G$.
For a subgroup $A$ of $G$, $A_G$ denotes the core of $A$ in $G$.
Let $\mathbb P$ be the
set of all primes and let $\pi\subseteq\mathbb P$. We write $O_\pi(G)$
for the largest normal $\pi$-subgroup of $G$ and put
$O_{p'}(G)=O_{\mathbb P\setminus\{p\}}(G)$.
The classes of all $p$-groups and all $\pi$-groups are denoted by $\cN_p$ and $\cG_\pi$, respectively.

A formation $\cF$ is \emph{hereditary} if it contains every subgroup
of each of its members.
The set $\pi(\cF)$ consists of all primes dividing the order of at
least one group in $\cF$. A group or subgroup belonging to $\cF$ is
called an $\cF$-group or an $\cF$-subgroup, respectively.

A \emph{formation function} $f$ assigns a formation $f(p)$ to each
prime $p$. We write $LF(f)$ for the class of all groups $G$ such that
$G/C_G(H/K)\in f(p)$ for every chief factor $H/K$ of $G$ and every
$p\in\pi(H/K)$. A formation $\cF$ is \emph{local} if
$\cF= LF(f)$ for some formation function $f$, called a \emph{local
definition} of $\cF$. Such a function is \emph{full} if
$f(p)=\cN_p f(p)$ for every prime $p$, and \emph{integrated} if
$f(p)\subseteq LF(f)$ for every prime $p$.
The uniquely full and integrated formation function defining a local formation $\cF$ is called  the \emph{canonical local definition} of $\cF$. It is denoted by uppercase Roman letters.

\begin{lemma}[{\cite[Chapter~A, Proposition~4.13]{DH}}]\label{Pr4_13DH}
\textup{(a)} A characteristically simple group is a direct product of
copies of a single simple group.

\textup{(b)} Let $G=G_1\times\cdots\times G_r$, where each $G_i$ is
nonabelian simple. A subgroup $S$ is subnormal in $G$ if and only if
it is the direct product of a subset of the factors $G_i$.

\textup{(c)} If $N$ is a minimal normal subgroup of $G$ and
$N\leq M\unlhd G$, then $N$ is a direct product of minimal normal
subgroups of $M$.
\end{lemma}

We shall use the following properties of mutually permutable products.
The first lemma follows from~\cite[Lemmas 4.1.10 and 4.1.12]{Bolister}.

\begin{lemma}\label{Lem1}
Let $A$ and $B$ be subgroups of $G$ and let $N\unlhd G$.
\begin{enumerate}
\item If $G=AB$ is a mutually permutable product, then
$G/N=(AN/N)(BN/N)$ is a mutually permutable product.
\item If $N\leq A\cap B$ and $G/N=(A/N)(B/N)$ is a mutually
permutable product, then $G=AB$ is a mutually permutable product.
\end{enumerate}
\end{lemma}

\begin{lemma}[{\cite[Lemma~4.1.21]{Bolister}}]\label{Lem2}
Let $G=AB$ be a mutually permutable product.
\begin{enumerate}
\item If $U\leq G$, then $(U\cap A)(U\cap B)$ is a subgroup of $G$,
and $U\cap A$ and $U\cap B$ are mutually permutable.
\item If $U\unlhd G$, then $(U\cap A)(U\cap B)\unlhd G$.
\item If $X\leq A$, $Y\leq B$ and $X\cap Y=A\cap B$, then $X$ and
$Y$ are mutually permutable. Moreover, $XY=(XY\cap A)(XY\cap B)$.
\end{enumerate}
\end{lemma}

\begin{lemma}[{\cite[Lemma~4.3.3]{Bolister}}]\label{Lem3}
Let $G=AB$ be a mutually permutable product.
\begin{enumerate}
\item If $N$ is a maximal normal subgroup of $G$, then
$\{AN,BN,(A\cap B)N\}\subseteq\{N,G\}$.
\item If $N$ is a nonabelian minimal normal subgroup of $G$, then
$\{A\cap N,B\cap N\}\subseteq\{N,1\}$ and $N=(N\cap A)(N\cap B)$.
\item If $N$ is a minimal normal subgroup of $G$, then either
$N\leq A\cap B$ or $[N,A\cap B]=1$.
\item If $N$ is a minimal normal subgroup of $G$, then
$\{A\cap N,B\cap N\}\subseteq\{N,1\}$.
\item Let $N$ be a minimal normal subgroup of $G$ contained in $A$,
and suppose that $B\cap N=1$. Then either $N\leq C_G(A)$ or
$N\leq C_G(B)$. Moreover, if $N$ is noncyclic, then $N\leq C_G(B)$.
\end{enumerate}
\end{lemma}

\begin{lemma}[{\cite[Lemma~4.3.11]{Bolister}}]\label{Lem4_3_11Bol}
If $1\ne G=AB$ is a mutually permutable product, then $A_G B_G\ne1$.
\end{lemma}

Following~\cite{Bolister},
two subgroups $A$ and $B$ of $G$ are called \emph{totally permutable}
if every subgroup of $A$ permutes with every subgroup of $B$.

\begin{lemma}[{\cite{Ball96}}]\label{LemBal96}
Let $\cF$ be a formation containing all supersoluble groups. Then
$\cF$ contains every group $G=AB$ in which $A$ and $B$ are totally
permutable $\cF$-subgroups.
\end{lemma}

\begin{lemma}[{\cite[Lemma~4.5]{Shem}}]\label{Lem4}
Let $f$ be a local definition of $\cF$. Then $G\in\cF$ if and only
if $G/\Fp(G)\in f(p)$ for every $p\in\pi(G)$.
\end{lemma}

\begin{lemma}[{\cite[Theorem~4.1]{Shem}}]\label{Th4_1Shem}
If $p$ divides $|G|$, then $\Fp(G)$ is the intersection of the
centralizers in $G$ of all chief factors of $G$ whose orders are
divisible by $p$.
\end{lemma}

A formation $\cF$ is called a \emph{Shemetkov formation} if every
minimal non-$\cF$-group is either a group of prime order or a Schmidt
group.

\begin{lemma}[{\cite[Corollary~4.3.13]{KamSel}}]\label{C4_3_13KamSel}
Let $F$ be the canonical local definition of a hereditary
Shemetkov formation $\cF$. Then $\cF$ has a formation function $f$
such that $f(p)=\cG_{\pi(F(p))}$ for $p\in\pi(\cF)$ and
$f(p)=\emptyset$ for $p\notin\pi(\cF)$.
\end{lemma}

\section{Proofs of Theorems \ref{Th1_2} and \ref{Th1_4}}

\begin{proof}[Proof of Theorem~\ref{Th1_2}]
\textup{(1)} Let $\cF= LF(f)$ and $\cX= LF(x)$, and suppose that
$f(p)$ is $\MP$-closed in $x(p)$ for every prime $p$. Suppose, to the
contrary, that $\cF$ is not $\MP$-closed in $\cX$. Choose a group $G$
of least order such that $G\in\cX$, $G=AB$ is a mutually permutable
product of $\cF$-subgroups $A$ and $B$, and $G\notin\cF$.

Let $N$ be a minimal normal subgroup of $G$. By Lemma~\ref{Lem1}(1),
$G/N$ is the mutually permutable product of $AN/N$ and $BN/N$.
Since $G/N\in\cX$, both factors belong to $\cF$, and $|G/N|<|G|$,
we have $G/N\in\cF$. As $\cF$ and $\cX$ are saturated formations,
it follows that $N$ is the unique minimal normal subgroup of $G$
and $\Phi(G)=1$. We distinguish two cases.

\smallskip
\noindent\emph{Case I.} Suppose that $N$ is an abelian $p$-group for some
prime $p$. Then $G=MN$ for a maximal subgroup $M$ of $G$, and
$N=C_G(N)=\Fp(G)=\mathrm{F}(G)$. Lemma~\ref{Lem3}(4) gives
$\{A\cap N,B\cap N\}\subseteq\{N,1\}$.

\textup{(a)} Suppose that $A\cap N=B\cap N=N$. Then $N\leq A\cap B$.
By the Dedekind identity, $A=A\cap MN=(A\cap M)N$ and
$B=(B\cap M)N$. By Lemma~\ref{Lem2}(1), $(A\cap M)(B\cap M)$ is
a subgroup of $G$. Since $MN=G=(A\cap M)(B\cap M)N$ and $M\cap N=1$,
we have $M=(A\cap M)(B\cap M)$. Lemma~\ref{Lem4} gives
$A/\Fp(A)\in f(p)$. Since $N\leq\Fp(A)$ and $N=C_G(N)$, it follows
that $O_{p'}(A)=1$ and $\Fp(A)$ is a $p$-group. As
$f(p)=\cN_p f(p)$, we obtain
\[
 A\cap M\cong (A\cap M)N/N=A/N\in f(p).
\]
Similarly, $B\cap M\in f(p)$. By Lemma~\ref{Lem2}(1), $A\cap M$
and $B\cap M$ are mutually permutable. Lemma~\ref{Lem4} gives
$G/\Fp(G)\in x(p)$, so $M\cong G/N\in x(p)$. Since $f(p)$ is
$\MP$-closed in $x(p)$, we have $G/C_G(N)\cong M\in f(p)$. Together
with $G/N\in\cF$, this gives $G\in\cF$, contrary to the choice of $G$.

\textup{(b)} Suppose that $A\cap N=1$. By Lemma~\ref{Lem3}(3),
$[N,A\cap B]=1$. Hence $A\cap B\leq C_G(N)=N$, and therefore
$A\cap B\leq N\cap A=1$. It follows from Lemma~\ref{Lem2}(3),
applied to arbitrary subgroups of $A$ and $B$, that $G=AB$ is a
totally permutable product.
Since $A,B\in\cF$, Lemma~\ref{LemBal96} gives $G\in\cF$, a contradiction.

\textup{(c)} If $B\cap N=1$, the same contradiction follows by
interchanging $A$ and $B$.

\textup{(d)} Lemma~\ref{Lem4_3_11Bol} rules out $A\cap N=B\cap N=1$.

\smallskip
\noindent\emph{Case II.} Suppose that $N$ is nonabelian. Since $N$ is
the unique minimal normal subgroup of $G$, we have $C_G(N)=1$.
By Lemma~\ref{Lem3}(2),
\[
 N=(N\cap A)(N\cap B),\qquad
 \{A\cap N,B\cap N\}\subseteq\{N,1\}.
\]
We consider the following cases.

\textup{(a)} Suppose first that $A\cap N=B\cap N=N$, so that
$N\leq A\cap B$. Since $A\in\cF$, we have $A/\mathrm{F}_q(A)\in f(q)$
for every $q\in\pi(A)$. Fix $p\in\pi(N)$. By Lemma~\ref{Pr4_13DH},
$N=N_1\times\cdots\times N_r$, where the $N_i$ are isomorphic
nonabelian simple groups. Thus $p\in\pi(N_i)$ for every $i$.
Since $O_{p'}(A)\cap N\unlhd N$, Lemma~\ref{Pr4_13DH} shows that
$O_{p'}(A)\cap N=1$. Hence $O_{p'}(A)$ centralizes $N$, and
$C_G(N)=1$ gives $O_{p'}(A)=1$. Thus $\Fp(A)$ is a $p$-group.
If $\Fp(A)\cap N\ne1$, then, by Lemma~\ref{Pr4_13DH},
\[
 \Fp(A)\cap N=N_{j_1}\times\cdots\times N_{j_t},
 \qquad \{j_1,\ldots,j_t\}\subseteq\{1,\ldots,r\},\quad t\geq1.
\]
This is impossible, since $\Fp(A)\cap N$ is a $p$-group and each
$N_{j_i}$ is nonabelian simple. Consequently, $\Fp(A)\cap N=1$ and
$\Fp(A)\leq C_A(N)\leq C_G(N)=1$. Hence $A/\Fp(A)\cong A\in f(p)$.
Similarly, $B\in f(p)$. By Lemma~\ref{Th4_1Shem} and the equality
$C_G(N)=1$, we have $\Fp(G)=1$. Since $G\in\cX$, Lemma~\ref{Lem4}
now gives $G\in x(p)$. As $f(p)$ is $\MP$-closed in $x(p)$, we have
$G\in f(p)$. This holds for every $p\in\pi(N)$, so $N/1$ is an
$f$-central chief factor of $G$. Together with $G/N\in\cF$, this
implies $G\in\cF$, a contradiction.

\textup{(b)} Suppose that $A\cap N=N$ and $B\cap N=1$. Since $N$ is
noncyclic, Lemma~\ref{Lem3}(5) gives $N\leq C_G(B)$. Hence
$B\leq C_G(N)=1$, so $G=A\in\cF$, a contradiction.

\textup{(c)} The case $B\cap N=N$ and $A\cap N=1$ follows by symmetry.

Thus $\cF$ is $\MP$-closed in $\cX$, proving part~\textup{(1)}.

\smallskip
\textup{(2)} Suppose that $\cF= LF(F)$ is $\MP$-closed in
$\cX= LF(X)$. Assume that $F(p)$ is not $\MP$-closed in $X(p)$ for
some prime $p$. Since $\cF\subseteq\cX$, their canonical
local definitions satisfy $F(p)\subseteq X(p)$. Choose a group $G$
of least order such that $G=AB\in X(p)$ is a mutually permutable
product of $F(p)$-subgroups $A$ and $B$, but $G\notin F(p)$. Let $N$ be a minimal
normal subgroup of $G$. Then $G/N\in F(p)$ by the choice of $G$.
Since $F(p)$ is a formation, $N$ is the unique minimal normal subgroup
of $G$. If $N$ were a $p$-group, then $G/N\in F(p)$ would imply
$G\in\cN_p F(p)=F(p)$, a contradiction. Hence $O_p(G)=1$.

By~\cite[Theorem~B.10.9]{DH}, there exists a faithful irreducible
$\mathbf F_pG$-module $U$, where $\mathbf F_p$ is the field of $p$
elements. Form the semidirect product $E=[U]G$. We show that
$E=(UA)(UB)$ is a mutually permutable product. Let $Y/U$ be any
subgroup of $UB/U$. Then $Y=U(Y\cap B)$, and
\begin{align*}
 (Y/U)(UA/U)
   &= \bigl(U(Y\cap B)/U\bigr)(UA/U) \\
   &= U(Y\cap B)A/U \\
   &= (UA/U)\bigl(U(Y\cap B)/U\bigr)=(UA/U)(Y/U).
\end{align*}

Thus $UA/U$ permutes with every subgroup of $UB/U$. Similarly, $UB/U$
permutes with every subgroup of $UA/U$. Since $U\leq UA\cap UB$,
Lemma~\ref{Lem1}(2) shows that $UA$ and $UB$ are mutually permutable.

Since $\cN_p F(p)=F(p)\subseteq\cF$, both $UA$ and $UB$ are
$\cF$-subgroups. The equality $U=C_E(U)=\Fp(E)$ gives
$E/\Fp(E)\cong G\in X(p)$. Thus $E\in\cN_p X(p)=X(p)\subseteq\cX$.
Since $\cF$ is $\MP$-closed in $\cX$, it follows that $E\in\cF$.
Now Lemma~\ref{Lem4} gives $G\cong E/\Fp(E)\in F(p)$, contrary
to the choice of $G$. This proves that $F(p)$ is $\MP$-closed in $X(p)$.

Conversely, suppose that $F(p)$ is $\MP$-closed in $X(p)$ for every
prime $p$. The canonical local definitions are full, so
part~\textup{(1)} shows that $\cF$ is $\MP$-closed in $\cX$.
\end{proof}

\begin{proof}[Proof of Theorem~\ref{Th1_4}]
Suppose that $\cF$ is weakly $\MP$-closed in $\cX$. Assume that
$F(p)$ is not weakly $\MP$-closed in $X(p)$ for some prime $p$.
Choose an $X(p)$-group $G$ of least order having two mutually permutable
$F(p)$-subgroups $A$ and $B$ such that $(|G:A|,|G:B|)=1$ but
$G\notin F(p)$. Then $G=AB$. By Lemma~\ref{Lem4_3_11Bol}, $G$ has
a minimal normal subgroup $N\ne1$. Since
\[
 |G:A|=\frac{|N|}{|A\cap N|}\,|G:AN|,\qquad
 |G:B|=\frac{|N|}{|B\cap N|}\,|G:BN|,
\]
we have $(|G/N:AN/N|,|G/N:BN/N|)=1$. The other hypotheses also hold
in $G/N$, so $|G/N|<|G|$ gives $G/N\in F(p)$. It follows that $N$
is the unique minimal normal subgroup of $G$ and $O_p(G)=1$.

As in the forward implication of Theorem~\ref{Th1_2}(2), there is a
faithful irreducible $\mathbf F_pG$-module $U$ over the field of $p$
elements. The same argument shows that the semidirect product $E=[U]G$
belongs to $\cX$ and that $E=(UA)(UB)$ is a mutually permutable
product of $\cF$-subgroups. Since
\[
 |E|=|U|\,|G|=|U|\,|A|\,|E:UA|,
\]
we have $|G:A|=|E:UA|$. Similarly, $|G:B|=|E:UB|$, and consequently
$(|E:UA|,|E:UB|)=1$. Since $\cF$ is weakly $\MP$-closed in $\cX$,
we obtain $E\in\cF$. Lemma~\ref{Lem4} now gives
$G\cong E/\Fp(E)\in F(p)$, a contradiction. Thus $F(p)$ is weakly
$\MP$-closed in $X(p)$ for every prime $p$.

Conversely, suppose that $F(p)$ is weakly $\MP$-closed in $X(p)$ for
every prime $p$, but that $\cF$ is not weakly $\MP$-closed in $\cX$.
Choose a group $G$ of least order such that $G\in\cX$, $G\notin\cF$,
and $G$ has two mutually permutable $\cF$-subgroups $A$ and $B$ with
$(|G:A|,|G:B|)=1$. Then $G=AB$. For every minimal normal subgroup $N$
of $G$, the hypotheses pass to $G/N$. Hence $G/N\in\cF$. Since $\cF$
is saturated, $N$ is the unique minimal normal subgroup of $G$ and
$\Phi(G)=1$. Thus there is a maximal subgroup $M$ of $G$ with $G=NM$
and $M_G=1$. By Lemma~\ref{Lem4_3_11Bol}, either $N\leq A$ or
$N\leq B$. We distinguish two cases.

\smallskip
\noindent\emph{Case I.} Suppose that $N$ is an abelian $p$-group.
Then $N\cap M=1$ and $N=C_G(N)=\Fp(G)$. By Lemma~\ref{Lem3}(4),
the following cases arise.

\textup{(a)} Suppose that $A\cap N=B\cap N=N$. Since $F$ and $X$
are full, the argument in Case~I(a) of the proof of
Theorem~\ref{Th1_2} shows that $M=(A\cap M)(B\cap M)\in X(p)$,
where $A\cap M$ and $B\cap M$ are mutually permutable $F(p)$-subgroups.
Since $A=N(A\cap M)$ and $B=N(B\cap M)$, we have
\begin{align*}
 |G| &= |N|\,|A\cap M|\,|M:A\cap M|=|A|\,|M:A\cap M|,\\
 |G| &= |B|\,|M:B\cap M|.
\end{align*}
Thus $|G:A|=|M:A\cap M|$ and $|G:B|=|M:B\cap M|$. Hence
$(|M:A\cap M|,|M:B\cap M|)=1$. Since $F(p)$ is weakly
$\MP$-closed in $X(p)$, we have $M\in F(p)$. Now
$G/C_G(N)\cong M\in F(p)$ and $G/N\in\cF$ imply $G\in\cF$,
contrary to the choice of $G$.

\textup{(b)} Suppose that $A\cap N=1$. Then $[N,A\cap B]=1$ by
Lemma~\ref{Lem3}(3). As $C_G(N)=N$, it follows that
$A\cap B\leq N\cap A=1$. Thus $A\cap B=1$. By Lemma~\ref{Lem2}(3),
$G=AB$ is a totally permutable product. Since $A,B\in\cF$,
Lemma~\ref{LemBal96} gives $G\in\cF$, a contradiction.

\textup{(c)} If $B\cap N=1$, the same argument with $A$ and $B$
interchanged gives $G\in\cF$, again a contradiction.

\smallskip
\noindent\emph{Case II.} Suppose that $N$ is nonabelian. Then $C_G(N)=1$.
By Lemma~\ref{Lem3}(2), we have the following cases.

\textup{(a)} Suppose that $A\cap N=B\cap N=N$. Fix $p\in\pi(N)$.
Since $N=N_1\times\cdots\times N_r$ is a direct product of isomorphic
simple groups, the argument in Case~II(a) of the proof of
Theorem~\ref{Th1_2} gives $A,B\in F(p)$ and $G\in X(p)$.
Since $F(p)$ is weakly $\MP$-closed in $X(p)$, we obtain $G\in F(p)$.
Thus $N/1$ is an $F$-central chief factor of $G$. As $G/N\in\cF$,
we obtain $G\in\cF$, a contradiction.

\textup{(b)} Suppose that $A\cap N=N$ and $B\cap N=1$.
By Lemma~\ref{Lem3}(5), $N\leq C_G(B)$, whence $B\leq C_G(N)=1$.
Thus $G=A\in\cF$, a contradiction.

\textup{(c)} Suppose that $B\cap N=N$ and $A\cap N=1$.
The same reasoning gives $A=1$ and hence $G=B\in\cF$, a contradiction.

This proves that $\cF$ is weakly $\MP$-closed in $\cX$.
\end{proof}

\section{Conclusion}

Theorems~\ref{Th1_2} and~\ref{Th1_4} reduce the problem of deciding
whether a local formation $\cF$ is $\MP$-closed or weakly
$\MP$-closed to checking the corresponding property for the values of
a suitable full formation function defining $\cF$. These values are
often easier to handle. Let us consider, for example, the Shemetkov formation.

\begin{theorem}\label{Th1_5}
Let $\cF$ be a hereditary local Shemetkov formation containing all
supersoluble groups. Then $\cF$ is $\MP$-closed.
\end{theorem}

\begin{proof}
Since $\pi(\cF)$ is the set of all primes, Lemma~\ref{C4_3_13KamSel}
gives a full formation function $f$ defining $\cF$ such that
$f(p)=\cG_{\pi(p)}$ for every prime $p$, where $\pi(p)$ is a set of
primes depending on $p$. 
Given that the formation $\mathfrak{G}_{\pi(p)}$ is closed under extensions, and in view of Theorem 4.3.16 \cite{Bolister}, it follows that $f(p)$ is $MP$-closed. Hence $\cF$ is $\MP$-closed by Theorem~\ref{Th1_2}.
\end{proof}

\medskip
{\scriptsize Faculty of Mathematics and Technologies of Programming, Research Laboratory ``Mathematics of Hybrid Intelligence Systems'', Francisk Skorina Gomel State University, Gomel, Belarus

\medskip
E-mail: formation56amail.ru, tivasilyeva@mail.ru}

\end{document}